\documentclass[a4paper,11pt,reqno]{amsart}
\usepackage[margin=2.5cm]{geometry}

\usepackage{amsmath,amssymb,amsthm}
\usepackage{mathrsfs}
\usepackage{indentfirst,color}
\usepackage[colorlinks,citecolor=red,linkcolor=blue,urlcolor=cyan]{hyperref}
\usepackage{graphicx}
\usepackage{tikz,tikz-cd}
\usepackage{bm}
\usepackage{enumitem}

\numberwithin{equation}{section}
\newtheorem{theorem}{Theorem}[section]
\newtheorem{lemma}[theorem]{Lemma}
\newtheorem{proposition}[theorem]{Proposition}
\newtheorem{corollary}[theorem]{Corollary}
\newtheorem{remark}[theorem]{Remark}

\newtheorem{conjecture}[theorem]{Conjecture}

\newcommand{\rtf}{r^-_{\mathrm{tf}}}
\DeclareMathOperator{\Ric}{Ric}
\DeclareMathOperator{\tr}{tr}
\DeclareMathOperator{\Id}{Id}
\DeclareMathOperator{\End}{End}
\DeclareMathOperator{\rank}{rank}
\DeclareMathOperator{\Vol}{Vol}

\newcommand{\ddbar}{\sqrt{-1}\partial\bar\partial}

\begin{document}

\title[Semi-negative holomorphic sectional curvature]{Compact K\"ahler Manifolds with Semi-negative Holomorphic Sectional Curvature}

\author[Chenghao Qing]{Chenghao Qing}
\address{Chenghao Qing: Yau Mathematical Sciences Center, Tsinghua University, Beijing 100084, China.}
\email{qingchenghao@amss.ac.cn}

\author[Wenxuan Wang]{Wenxuan Wang}
\address{Wenxuan Wang: Institute of Mathematics, Academy of Mathematics and Systems Science, Chinese Academy of Sciences, Beijing 100190, China.}
\email{wxwang@amss.ac.cn}

\author[Xuande Wang]{Xuande Wang}
\address{Xuande Wang: Institute of Mathematics, Academy of Mathematics and Systems Science, Chinese Academy of Sciences, Beijing 100190, China.}
\email{wangxuande@amss.ac.cn}

\author[Xiangyu Zhou]{Xiangyu Zhou}
\address{Xiangyu Zhou: Institute of Mathematics, Academy of Mathematics and Systems Science, Chinese Academy of Sciences, Beijing 100190, China.}
\email{xyzhou@math.ac.cn}

\thanks{The first author was supported by the China Postdoctoral Science Foundation (No. 2025M773087).
The fourth author was supported by National Key R\&D Program of China (No. 2021YFA1003100) and by the National Natural Science Foundation of China (No. 12288201). 
}

\begin{abstract}
    In this paper, we establish a structure theorem for a connected compact K\"ahler manifold $X$ with semi-negative holomorphic sectional curvature, which asserts that there exists a finite unramified cover admitting a holomorphic and metric torus bundle over a projective manifold with ample canonical bundle.
    Moreover, we prove that its canonical bundle $K_X$ is semi-ample. This result partially solves the Abundance Conjecture with a curvature condition.
\end{abstract}



\maketitle

\section{Introduction}
 Heier--Lu--Wong--Zheng~\cite{HLWZ18} obtained a structure theorem: for any projective manifold $X$ admitting a K\"ahler metric with semi-negative holomorphic sectional curvature, there exists a finite unramified cover $X'$ of $X$ biholomorphic to the product of an abelian variety and a projective manifold $B$. Hence it is natural to consider the structure of compact K\"ahler manifolds with semi-negative holomorphic sectional curvature and ask more about the properties of the base $B$ and the fiber $T$. Based on their results, there is a natural conjecture as follows:
\begin{conjecture}\label{Conj}
     Let $X$ be a compact K\"ahler manifold with semi-negative holomorphic sectional curvature. Then there exists a finite unramified cover $X'$ of $X$ such that $X'$ is a holomorphic and metric fiber bundle over a compact K\"ahler manifold $B$ with semi-negative holomorphic sectional curvature and ample canonical bundle, and the fiber is a flat complex torus.
\end{conjecture}
Recall that a holomorphic and metric fiber bundle is a holomorphic fiber bundle with local trivializations being isometric. In this paper, we solve Conjecture~\ref{Conj}, establishing the following structure theorem:

\begin{theorem}\label{thm:torus-bundle}
    Let $(X,h)$ be a connected compact K\"ahler manifold of complex dimension $n$ with semi-negative holomorphic sectional curvature.
    Put $\nu=\nu(K_X)$. 
    Then there exists a finite unramified cover $X'\to X$ such that $X'$ is a holomorphic and metric fiber bundle
    \begin{equation*}
        f:X'\longrightarrow B
    \end{equation*}
    over a connected projective manifold $B$ of dimension $\nu$, with semi-negative holomorphic sectional curvature, and the fiber is a flat complex torus of dimension $n-\nu$. 
    Moreover, if $\nu>0$, then $K_B$ is ample and
    \begin{equation}\label{eq:main-canonical}
        K_{X'}\cong f^*K_B.
    \end{equation}
    If $\nu=0$, take $B$ to be a point. 
    If $\nu=n$, take the fiber to be a point.
    
\end{theorem}

\begin{remark}
\leavevmode
    \begin{enumerate}
        \item Replacing the holomorphic sectional curvature by the holomorphic bisectional curvature, it is, in fact, a conjecture of Yau~\cite[p.264]{WZ02}. Wu--Zheng~\cite{WZ02} confirmed Yau's conjecture under the additional assumption that the metric of $X$ is real analytic. Then Liu~\cite{Liu14} removed the technical assumption that the metric is real analytic by using the K\"ahler-Ricci flow, and hence solved Yau's conjecture. It should be noted that Theorem~\ref{thm:torus-bundle} gives another proof of Yau's conjecture.
        \item Also, we give an answer to the semi-negative case of \cite[Problem~3.7]{Mat22} in Theorem~\ref{thm:torus-bundle} and Proposition~\ref{prop:splitting along a flat subbundle}.
    \end{enumerate}
\end{remark}

We now consider the positivity of the canonical bundle.
Let $(X,h)$ be a connected compact K\"ahler manifold and $H_h$ the holomorphic sectional curvature associated to $h$.
In \cite{WY16a}, Wu--Yau showed that the canonical bundle $K_X$ is ample if $X$ is projective and $H_h<0$, which confirmed Yau's conjecture that the canonical bundle of a projective manifold is ample if it admits a K\"ahler metric with negative holomorphic sectional curvature. 
Tosatti--Yang~\cite{TY17} proved that $K_X$ is nef if $H_h\leq 0$.
Combining this result with \cite[Theorem~7]{WY16a}, they dropped the projectivity assumption in Wu--Yau's theorem (see an alternative approach via the K\"ahler–Ricci flow by Nomura \cite{Nom18}).
Diverio--Trapani~\cite{DT19} obtained ampleness of $K_X$ when $H_h$ is quasi-negative, that is, the holomorphic sectional curvature $H_h$ is semi-negative everywhere and strictly negative at a point (a proof via the K\"ahler--Ricci flow was given by Xia~\cite{Xia21}).
Wu--Yau~\cite{WY16b} gave a unified proof of these results.
More recently, if $h$ is merely a Hermitian metric on the K\"ahler manifold $X$, Tang \cite{Tang26} (resp. Wan \cite{Wan26}) obtained nefness (resp. ampleness) of $K_X$ when $H_h$ is semi-negative (resp. quasi-negative).

In the following discussion, we assume that $(X,h)$ is a connected compact K\"ahler manifold of complex dimension $n$ with semi-negative holomorphic sectional curvature $H_h$. We denote the associated (1,1)-form of $h$ by $\omega_h$, i.e., $\omega_h=\sqrt{-1}h_{i\bar{j}}dz^i\wedge d\bar{z}^j$, where we adopt the Einstein summation convention from now on.

For a nef line bundle $L$ over $X$, its numerical dimension is defined by
\begin{equation*}
    \nu(L)=\max\{k=0,1,\cdots,n:c_1(L)^k\neq0 \text{ in } H^{2k}(X,\mathbb R)\}.
\end{equation*}
Let $R^h$ be the curvature tensor of $h$.
Following \cite[Definitions 1.3--1.4]{HLWZ18},  define the truly flat subspace of $T_x X$ at a point $x\in X$ by
\begin{equation}\label{eq:truly flat subspace}
    V_x=\{u \in T_x X:R^h(u,\bar v,w,\bar z)=0 \text{ for all }v,w,z\in T_x X\},
\end{equation}
and an invariant of $X$ by letting $\rtf(X)=n-\min_{x\in X}\dim V_x$, which records the maximal non-flat information. By \cite[Corollary~1.8]{HLWZ18}, if $X$ is projective, there is a chain of inequalities
\begin{equation*}
   \kappa(K_X)\leq\nu(K_X) \leq\rtf(X)\leq n(K_X),
\end{equation*}
where $\kappa(K_X)$ is the Kodaira dimension and $n(K_X)$ is the nef dimension of $K_X$. Roughly speaking, contracting $K_X$-numerically trivial curves through general point of $X$ gives a nef reduction map $f: X\dashrightarrow Y$. Then the nef dimension of $K_X$ is defined to be the dimension of the target variety $Y$, see \cite{BC+02} for the precise definition.

The Abundance Conjecture asserts that $K_X$ is semi-ample since it is nef, which would imply that this is a chain of equalities. 
In this paper, we prove the semi-ampleness of $K_X$ under the assumption that the holomorphic sectional curvature is semi-negative. In other words, the Abundance Conjecture holds under this semi-negative curvature condition.
\begin{theorem}\label{thm:main}
Let $(X,h)$ be a connected compact K\"ahler manifold with semi-negative holomorphic sectional curvature. 
Then $K_X$ is semi-ample. 
Moreover,
\begin{equation}\label{eq:main-equality}
 \kappa(K_X)=\nu(K_X)=\rtf(X).
\end{equation}

\end{theorem}
There exists a smooth Hermitian metric on $K_X$ with semi-positive curvature if it is semi-ample. Using Yau's celebrated theorem~\cite{Yau-CPAM}, we have the following corollary, which answers \cite[Question~1.3]{DT19} affirmatively.
\begin{corollary}
    There exists a K\"ahler metric on $X$ with semi-negative Ricci curvature.
\end{corollary}
Together with Theorems~\ref{thm:torus-bundle} and~\ref{thm:main}, the following corollary confirms \cite[Conjecture~1.11]{HLWZ18}.
\begin{corollary}\label{cor:projective-cover}
    If $X$ is projective, then
    \begin{equation*}
        \kappa(K_X)=\nu(K_X)=\rtf(X)=n(K_X).
    \end{equation*}
\end{corollary}

Organizations. 
In Section~\ref{sec:preliminaries}, following \cite{WY16a}, we construct a family of new metrics and deduce a family of endomorphisms. 
Using these metrics, we define a family of weighted volume forms and establish several convergence theorems with respect to these measures.
In Section~\ref{sec:flat subbundle}, we establish a convergence theorem for those endomorphisms, thereby obtaining a splitting of the holomorphic tangent bundle along a flat subbundle, which is exactly the image of the limit. 
In Section~\ref{sec:structure thm}, since the flat subbundle forms a foliation, by applying \cite[Theorem~1.1]{DPPT24}, we obtain sufficiently many compact leaves. Choosing a special one, we can then construct a flat torus bundle after passing to a finite unramified cover.
In Section~\ref{sec:semi-ampleness}, we complete the proof of Theorem~\ref{thm:torus-bundle}, and deduce Theorem~\ref{thm:main} and Corollary~\ref{cor:projective-cover}.

\section{Preliminaries for the Following Proof}\label{sec:preliminaries}
\subsection{Construction of the approximating metrics}
The Ricci form of $\omega_h$ is given by
\begin{equation*}
    \Ric(\omega_h)=-\ddbar\log\det(h_{i\bar j}).
\end{equation*}
Set
\begin{equation*}
    \alpha:=2\pi c_1(K_X)=[-\Ric(\omega_h)].
\end{equation*} 
By \cite{TY17}, $\alpha$ is nef and $\alpha+\varepsilon[\omega_h]$ is K\"ahler for any $0<\varepsilon\leq1$. Then \cite[Proposition 8]{WY16a} gives a smooth function $u_\varepsilon$ for every $\varepsilon$ such that
\begin{equation}\label{eq:MA}
    \omega_\varepsilon=-\Ric(\omega_h)+\varepsilon \omega_h+\ddbar u_\varepsilon>0,
 \qquad \omega_\varepsilon^n=e^{u_\varepsilon}\omega_h^n,
\end{equation}
and $\sup u_\varepsilon<C$ uniformly for some positive constant $C$. Then we have
\begin{equation}\label{eq:ricci epsilon}
    \Ric(\omega_\varepsilon)=-\omega_\varepsilon+\varepsilon\omega_h.
\end{equation}
Set $\nu=\nu(K_X)$, $m=n-\nu$ and $V(\varepsilon)=\int_X\omega_\varepsilon^n=(\alpha+\varepsilon[\omega_h])^n$. Then we have
\begin{lemma}\label{lem:volume}
\begin{equation*}
 V(\varepsilon)=\sum_{\ell=m}^n c_\ell\varepsilon^\ell,
 \qquad
 c_\ell=\binom n\ell\alpha^{n-\ell}\cdot[\omega_h]^\ell \geq 0.
\end{equation*}
In particular, $V(\varepsilon)=c_m\varepsilon^m+O(\varepsilon^{m+1})$ and $c_m>0$.
\end{lemma}
\begin{proof}
Mixed intersections of nef classes are nonnegative. By the definition of numerical dimension $\nu(K_X)=\nu$,
$\alpha^j\cdot[\omega_h]^{n-j}=0$ for $j>\nu$, whereas
$\alpha^\nu\cdot[\omega_h]^{n-\nu}>0$. Expanding the polynomial proves the claim.
\end{proof}
Define the normalized density function $\rho_\varepsilon$ by
\begin{equation}\label{eq:rho}
 \rho_\varepsilon\omega_h^n=\frac{\omega_\varepsilon^n}{V(\varepsilon)}=\frac{\omega_\varepsilon^n}{\int_X\omega_\varepsilon^n},\qquad
 \int_X\rho_\varepsilon\,\omega_h^n=1.
\end{equation}
If we denote $\omega_h^n$ by $dV$, then $\rho_\varepsilon \,dV$ is a weighted volume form, and in the following sections we will consider convergence with respect to it.

Let $g_\varepsilon$ be the K\"ahler metric associated with $\omega_\varepsilon$. Define an endomorphism $A_\varepsilon\in\End(TX)$ by
\begin{equation*}
 g_\varepsilon(A_\varepsilon u,v)=\varepsilon h(u,v),\qquad u,v\in TX.
\end{equation*}
The endomorphism $A_\varepsilon$ is positive definite and self-adjoint with respect to $h$. Set $s_\varepsilon=\tr (A_\varepsilon)=\varepsilon\tr_{\omega_\varepsilon}(\omega_h)$.

Now for a semi-positive Hermitian endomorphism $A\in\End(T_x X)$ for some point $x\in X$, take a unitary eigenbasis $\{e_i\}_{i=1}^n$ of $A$ with respect to $h$ with eigenvalues $a_1,\cdots,a_n\geq 0$ and set
\begin{equation*}
 \mathcal S_x(A)=-\sum_{i,j=1}^n R^h_{i\bar i j\bar j}a_i a_j,
\end{equation*}
where $R^h_{i\bar i j\bar j}=R^h(e_i,\bar e_i,e_j,\bar e_j)$. Following \cite{Berger66}, we can obtain the following lemma:
\begin{lemma}\label{lem:scalar curvature}
    The expression $\mathcal S_x(A)$ is independent of the choice of eigenbasis and $\mathcal S_x(A)\geq0$. It vanishes if and only if $H_h$ vanishes in every nonzero direction of $\operatorname{Im} A$. In particular, the scalar curvature $s_h\leq 0$ and vanishes at $x\in X$ if and only if $H_h$ vanishes. 
\end{lemma}
\begin{proof}
    Let $d\sigma$ be the normalized invariant measure on the unit sphere of $T_xX$. For a unit vector $u\in T_xX$, put $w=A^{1/2}v$. Then by Berger’s averaging trick we have
    \begin{equation*}
        0\geq \int_{|v|=1} R^h(w,\bar w,w,\bar w)\, d\sigma(v)=\frac{2}{n(n+1)}\sum_{i,j=1}^n R^h_{i\bar i j\bar j}a_ia_j =-\frac{2}{n(n+1)}\mathcal{S}_x(A).
    \end{equation*}
    Hence we are done. And one can observe that $\mathcal S_x(\Id)=-s_h(x)$, where $s_h$ is the scalar curvature of $h$ and $\Id$ is the identity endomorphism.  
\end{proof}

\begin{remark}
\leavevmode
\begin{enumerate}
    \item Furthermore, if $P$ is an orthogonal projection to the tangent bundle of a totally geodesic submanifold $Z\subset X$, then $\mathcal S_x(P)=-s_{h_Z}(x)$, where $h_Z=h|_Z$.
    \item It should be remarked that $\mathcal{S}_x(A)$ is a kind of an invariant of the real bisectional curvature defined in \cite[Definition~1.2]{YZ19}
\end{enumerate}
\end{remark}

Let $T_\varepsilon=\nabla^{g_\varepsilon}-\nabla^h$, where $\nabla^{g_\varepsilon}$ and $\nabla^h$ are Chern connections of $g_\varepsilon$ and $h$ respectively. Then we denote the squared norm of this $(2,1)$-tensor by $\mathcal{T}_\varepsilon=|T_\varepsilon|^2$, where the two covariant indices are contracted by $g_\varepsilon$ and the contravariant index using $h$. Then we have the following formula, which is an invariant of \cite[(3.5)]{WY16a}.
\begin{lemma}\label{lem:chern-lu identity}
    Let $\Delta_{g_\varepsilon}$ be the complex Laplacian. Then we have
    \begin{equation}\label{eq:chern-lu identity}
        \Delta_{g_\varepsilon}s_\varepsilon=\varepsilon \mathcal{T}_\varepsilon-s_\varepsilon+ \operatorname{tr}(A_\varepsilon^2)+ \varepsilon^{-1}\mathcal S(A_\varepsilon).
    \end{equation}
    Consequently,
\begin{equation}\label{eq:trace estimate}
 s_\varepsilon\leq n
\end{equation}
and
\begin{equation}\label{eq:integration}
 \int_Xs_\varepsilon\rho_\varepsilon\,dV
 =\varepsilon\int_X\mathcal{T}_\varepsilon\rho_\varepsilon\,dV
  +\int_X\tr(A_\varepsilon^2)\rho_\varepsilon\,dV
  +\varepsilon^{-1}\int_X \mathcal S(A_\varepsilon)\rho_\varepsilon\,dV.
\end{equation}
\end{lemma}
\begin{proof}
    Firstly, choose normal coordinates with respect to $h$ and diagonalize $g_\varepsilon$ at a given point $x\in X$, writing $(g_\varepsilon)_{i\bar j}=b_i\delta_{ij}$. Then from $(T_\varepsilon)^k_{ij}=\Gamma^k_{ij}(g_\varepsilon)-\Gamma^k_{ij}(h)$ we have
    \begin{equation*}
        \mathcal{T}_\varepsilon=\sum_{i,j,k}\frac{|\partial_i(g_\varepsilon)_{j\bar k}|^2}{b_ib_jb^2_k}
    \end{equation*}
    at $x$, and we assume that the following equalities are computed at $x$. 
    Recall that by \cite[equation (3.5)]{WY16a} we have
    \begin{equation*}
        \Delta_{g_\varepsilon} s_\varepsilon = \varepsilon\left(\sum_{i,j,k}\frac{|\partial_i (g_\varepsilon)_{j\bar k}|^2}{b_ib_jb^2_k}+\sum_i \frac{\Ric(g_\varepsilon)_{i\bar i}}{b_i^2}-\sum_{i,j}\frac{R^h_{i\bar ij\bar j}}{b_i b_j} \right).
    \end{equation*}
    Using \eqref{eq:ricci epsilon}, the second term in the bracket becomes $-\sum_i b_i^{-1}+\varepsilon\sum_i b_i^{-2}$. Notice that $s_\varepsilon=\varepsilon\sum_i b_i^{-1}$, $\tr(A^2_\varepsilon)=\varepsilon^2\sum_i b_i^{-2}$, and $\mathcal S_x(A_\varepsilon)=-\varepsilon^2\sum_{i,j}R^h_{i\bar ij\bar j}(b_ib_j)^{-1}$. Hence we prove \eqref{eq:chern-lu identity}. Next, at a maximum of $s_\varepsilon$ we have
    \begin{equation*}
        0\geq-\sum_i \frac{\varepsilon}{b_i}+\sum_i(\frac{\varepsilon}{b_i})^2.
    \end{equation*}
    Using the Cauchy--Schwarz inequality, $n\sum_i(\frac{\varepsilon}{b_i})^2\geq\left(\sum_i \frac{\varepsilon}{b_i}\right)^2$. Hence we have $s_\varepsilon\leq n$. 
    Finally, \eqref{eq:integration} follows from integrating \eqref{eq:chern-lu identity} with respect to the normalized volume form $\rho_\varepsilon \,dV$. 
\end{proof}

\subsection{Convergence under a normalized density function}

\begin{lemma}\label{lem:eigenvalues}
Let $\sigma_k(A)$ be the $k$-th elementary symmetric function of the eigenvalues of the endomorphism $A$, with $\sigma_0=1$. Then for $0\leq k\leq n$
\begin{equation}\label{eq:eigenvalues}
 \int_X\sigma_k(A_\varepsilon)\rho_\varepsilon\,dV
  =\frac{\varepsilon^kV^{(k)}(\varepsilon)}{k!V(\varepsilon)}
  \longrightarrow\binom mk,\qquad \text{as } \varepsilon\rightarrow 0,
\end{equation}
where $V^{(k)}(\varepsilon)$ is the $k$-th derivative of $V(\varepsilon)$ and $\binom{m}{k}=0$ for $k>m$.
\end{lemma}
\begin{proof}
Since
\begin{equation*}
    \sigma_k(A_\varepsilon)=\varepsilon^k\binom{n}{k}\frac{\omega_h^k\wedge \omega_\varepsilon^{n-k}}{\omega_\varepsilon^n}
\end{equation*}
and
\begin{equation*}
    V^{(k)}(\varepsilon)=n(n-1)\cdots(n-k+1)[\omega_h]^k \cdot (\alpha+\varepsilon[\omega_h])^{n-k},
\end{equation*}
we have
\begin{equation*}
     \int_X\sigma_k(A_\varepsilon)\omega_\varepsilon^n
 =\int_X\varepsilon^k\binom nk \omega_h^k\wedge \omega_\varepsilon^{n-k}=\varepsilon^k\binom nk [\omega_h]^k\cdot(\alpha+\varepsilon[\omega_h])^{n-k}
 =\frac{\varepsilon^k}{k!}V^{(k)}(\varepsilon).
\end{equation*}
Dividing by $V(\varepsilon)$ and using \eqref{eq:rho} gives the equality in \eqref{eq:eigenvalues}.
The limit follows from Lemma~\ref{lem:volume}.
\end{proof}

\begin{lemma}\label{lem:convergence of T_epsilon and S(A_epsilon)}
With the same notation as before, we have
\begin{equation}\label{eq:convergence of T_epsilon and S(A_epsilon)}
 \varepsilon\int_X\mathcal{T}_\varepsilon\rho_\varepsilon\,dV\longrightarrow0,
 \qquad
 \varepsilon^{-1}\int_X\mathcal S(A_\varepsilon)\rho_\varepsilon\,dV\longrightarrow0.
\end{equation}

\end{lemma}
\begin{proof}
Set
\begin{equation*}
     D_\varepsilon=\varepsilon\int_X\mathcal{T}_\varepsilon\rho_\varepsilon\,dV
       +\varepsilon^{-1}\int_X\mathcal S(A_\varepsilon)\rho_\varepsilon\,dV\geq0.
\end{equation*}
Using the fact that $(\tr A_\varepsilon)^2=\tr(A_\varepsilon^2)+2\sigma_2(A_\varepsilon)$, by \eqref{eq:integration} we have
\begin{equation*}
    \begin{aligned}
D_{\varepsilon} &= \int_{X} s_{\varepsilon} \rho_{\varepsilon} \,dV - \int_{X} \operatorname{tr}(A_{\varepsilon}^2) \rho_{\varepsilon} \,dV \\
&= \int_{X} s_{\varepsilon} \rho_{\varepsilon} \,dV + 2 \int_{X} \sigma_2(A_{\varepsilon}) \rho_{\varepsilon} \, dV - \int_{X} (\operatorname{tr} A_{\varepsilon})^2 \rho_{\varepsilon} \, dV.
\end{aligned}
\end{equation*}
    Note that $s_\varepsilon=\tr(A_\varepsilon)=\sigma_1(A_\varepsilon)$. Then
    \begin{equation*}
        \begin{aligned}
        D_\varepsilon+\int_X(s_\varepsilon-m)^2\rho_\varepsilon\,dV
        &=(1-2m)\int_X\sigma_1(A_\varepsilon)\rho_{\varepsilon} \,dV+2\int_X\sigma_2(A_{\varepsilon})\rho_{\varepsilon} \, dV+m^2 \\
        &=\frac{\varepsilon^2V''(\varepsilon)+(1-2m)\varepsilon V'(\varepsilon)+m^2V(\varepsilon)}{V(\varepsilon)} \\
        &=\frac{\displaystyle\sum_{\ell=m+1}^n(\ell-m)^2c_\ell\varepsilon^\ell}
         {\displaystyle\sum_{\ell=m}^n c_\ell\varepsilon^\ell}
         =O(\varepsilon).
    \end{aligned}
    \end{equation*}
Letting $\varepsilon$ tend to zero, \eqref{eq:convergence of T_epsilon and S(A_epsilon)} holds.
\end{proof}

Set $v_\varepsilon=u_\varepsilon-\sup_X u_\varepsilon$. Then $\sup_X v_\varepsilon=0$ and $v_\varepsilon$ cannot converge uniformly to $-\infty$. From \eqref{eq:MA} and \eqref{eq:rho}, we have
\begin{equation}\label{eq:rho2}
    \rho_\varepsilon=\frac{\omega_\varepsilon^n/\omega_h^n}{\int_X \omega_\varepsilon^n}=\frac{e^{u_\varepsilon}}{\int_X e^{u_\varepsilon}\,dV}=\frac{e^{v_\varepsilon}}{\int_X e^{v_\varepsilon}\,dV}.
\end{equation}
We now show that $\rho_\varepsilon$ is uniformly bounded. Firstly, by \eqref{eq:MA}, we find that
\begin{equation*}
    \ddbar v_\varepsilon=\omega_\varepsilon+\Ric(\omega_h)-\varepsilon\omega_h\geq-C\omega_h
\end{equation*}
for some constant $C$, uniformly for $0<\varepsilon\leq 1$, which implies that $v_\varepsilon$ are $C\omega_h$-plurisubharmonic.
Then by \cite[Lemma 3.1]{DT19} (see also \cite[Proposition 8.4]{GZ17}), there exists a subsequence $v_{\varepsilon_k}$ converging in $L^1(X)$, and the limit coincides a.e. with a uniquely determined $C\omega_h$-plurisubharmonic $v$. This implies that $\int_X v_\varepsilon\,dV$ and hence $\int_X e^{v_\varepsilon}\,dV$ are uniformly bounded from below. If not, we can extract a convergent subsequence from a subsequence of $v_\varepsilon$ whose integral over $X$ tends to $-\infty$. This contradicts the convergence of the extracted subsequence. Therefore, from \eqref{eq:rho2} we obtain that $\rho_\varepsilon$ is uniformly bounded.

\begin{proposition}\label{prop:weighted convergence}
    \begin{equation}\label{eq:L1decay}
        \int_X|\nabla^hA_\varepsilon|_h\rho_\varepsilon\,dV\longrightarrow0.
    \end{equation}
\end{proposition}
\begin{proof}
    Using the normal coordinates as in the proof of Lemma~\ref{lem:chern-lu identity} and noting that $(A_\varepsilon)^j_i=\varepsilon g^{j\bar k}_\varepsilon h_{i\bar k}$, at the given point $x$ we have
    \begin{equation*}
        (\nabla^h_k A_\varepsilon)^j_i=\varepsilon\partial_k g_\varepsilon^{j\bar i}=-\frac{\varepsilon}{b_i b_j}\partial_k (g_\varepsilon)_{i\bar j}=-\frac{\varepsilon}{b_i}(T_\varepsilon)^j_{ik},
    \end{equation*}
    since $(T_\varepsilon)^j_{ik}=\Gamma^j_{ik}(g_\varepsilon)-\Gamma^j_{ik}(h)=b_j^{-1} \partial_k(g_\varepsilon)_{i\bar j}$ at $x$. Hence we have
    \begin{equation}\label{eq:norm of the derivative of the shift}
        |\nabla^h A_\varepsilon|_h^2=\sum_{i,j,k}(\frac{\varepsilon}{b_i})^2|(T_\varepsilon)^j_{ik}|^2=\sum_{i,j,k}\frac{\varepsilon}{b_i b_k}|(T_\varepsilon)^j_{ik}|^2\cdot \frac{\varepsilon b_k}{b_i}.
    \end{equation}
    Using \eqref{eq:trace estimate}, $s_\varepsilon=\varepsilon\sum_i b_i^{-1}$ and $\tr_{\omega_h}(\omega_\varepsilon)=\sum_k b_k$, we have the following estimate
    \begin{equation*}
        \varepsilon\frac{b_k}{b_i}\leq s_\varepsilon\tr_{\omega_h}(\omega_\varepsilon)\leq n\tr_{\omega_h}(\omega_\varepsilon).
    \end{equation*}
    Then from \eqref{eq:norm of the derivative of the shift} we have
    \begin{equation*}
         |\nabla^h A_\varepsilon|_h^2\leq n\tr_{\omega_h}(\omega_\varepsilon)\sum_{i,j,k}\frac{\varepsilon}{b_i b_k}|(T_\varepsilon)^j_{ik}|^2=n\tr_{\omega_h}(\omega_\varepsilon)(\varepsilon \mathcal{T_\varepsilon}).
    \end{equation*}
    On the other hand,
    \begin{equation*}
        \int_X \tr_{\omega_h}(\omega_\varepsilon)\,dV=n\int_X \omega_\varepsilon\wedge\omega_h^{n-1}=n(\alpha+\varepsilon[\omega_h])\cdot[\omega_h]^{n-1}\leq C
    \end{equation*}
    for some constant $C$. Since $\rho_\varepsilon$ is uniformly bounded, $\int_X\tr_{\omega_h}(\omega_\varepsilon)\rho_\varepsilon \,dV$ is also uniformly bounded. Then the Cauchy--Schwarz inequality gives
    \begin{equation*}
        \int_X |\nabla^hA_\varepsilon|_h\rho_\varepsilon\,dV \leq \sqrt{n}\left(\int_X \tr_{\omega_h}(\omega_\varepsilon)\rho_\varepsilon \,dV\right)^{1/2}\left(\varepsilon\int_X \mathcal{T_\varepsilon}\rho_\varepsilon \,dV\right)^{1/2}, 
    \end{equation*}
    which tends to zero by Lemma~\ref{lem:convergence of T_epsilon and S(A_epsilon)}.
\end{proof}

\section{Splitting of the Holomorphic Tangent Bundle along a Flat Subbundle}\label{sec:flat subbundle}
We retain the notation of Section~\ref{sec:preliminaries} in this and the next section. In particular, $m=n-\nu(K_X)$ and $dV=\omega_h^n$.
\subsection{Compactness of sections under a density function}
\begin{theorem}\label{thm:compactness}
    Let $(X,h)$ be a connected compact K\"ahler manifold, and let $(\mathcal{E},\nabla)$ be a Hermitian vector bundle with a Hermitian connection. Let $B_j$ be smooth sections of $\mathcal{E}$ uniformly bounded in $L^\infty$. Let $v_j$ be smooth $C\omega_h$-plurisubharmonic functions on $X$ with $\sup_X v_j=0$. Put $\rho_j={e^{v_j}}/{\int_Xe^{v_j}\,dV}$. Now if
    \begin{equation}\label{eq:weighted convergence}
        \delta_j:=\int_X |\nabla B_j|\rho_j \,dV\longrightarrow0,
    \end{equation}
    then, up to a subsequence, $\{B_j\}$ converges a.e. to a smooth parallel section $B$ of $(\mathcal{E},\nabla)$.
\end{theorem}
\begin{proof}
To obtain our result, we need to overcome the effect of $\rho_j$. For this reason, we define a cut-off function $\chi_{j,R}=\max\{1+v_j/R,0\}$, which is Lipschitz and satisfying $1+\frac{v_j}{R} \leq\chi_{j,R}\leq 1$. By the argument in the last section, there exists a positive constant $M$ such that $\int_X v_j dV\geq -M$ for every $j$. As $\Delta_h v_j\geq-nC$, we can obtain $\Delta_h\chi_{j,R}\geq-nC/R$ in the sense of distribution. Therefore, integration by parts gives
\begin{equation}\label{eq:estimate of the derivative}
    \int_X|\partial \chi_{j,R}|_h^2dV=-\int_X \chi_{j,R}\Delta_h\chi_{j,R}dV\leq \frac{nC}{R}\Vol(X).
\end{equation}
Define $F_{j,R}=\chi_{j,R}B_j$, hence
\begin{equation}\label{eq:W1,1 estimate 1}
    \|B_j-F_{j,R}\|_{L^1}=\int_X(1-\chi_{j,R})|B_j|dV\leq -\frac{1}{R}\int_X v_j|B_j|\,dV\leq \frac{C_1}{R}
\end{equation}
since $B_j$ are uniformly bounded in $L^\infty$. Since $\{\chi_{j,R}>0\}=\{v_j>-R\}$, it can be seen that $1\leq\Vol(X)e^R\rho_j$ on this set. Therefore, we can give the following estimate:
\begin{equation}\label{eq:W1,1 estimate 2}
    \begin{aligned}
    \|\nabla F_{j,R}\|_{L^1}\leq& \int_X |d\chi_{j,R}||B_j|dV+\int_X\chi_{j,R}|\nabla B_j|dV \\
    \leq &\frac{C_2}{\sqrt R}+\int_{\{\chi_{j,R}>0\}}|\nabla B_j|dV
    \leq \frac{C_2}{\sqrt R}+\Vol(X)e^R\delta_j.
    \end{aligned}
\end{equation}
where \eqref{eq:estimate of the derivative} is used. For sufficiently small $\delta_j$, choose $R_j=\log\frac 1{\sqrt{\delta_j}}$ and let $F_j=F_{j,R_j}$. By \eqref{eq:W1,1 estimate 1} and \eqref{eq:W1,1 estimate 2} we can obtain that $\|B_j-F_j\|_{L^1}\to 0$ and $\|\nabla F_j\|_{L^1}\to 0$. Rellich's lemma implies that $F_j\to B$ in $L^1$ for some section $B\in L^1(X,\mathcal E)$, and hence $B_j\to B$ in $L^1$. Furthermore, $\nabla B=0$ as distribution gives the smoothness of $B$ by the elliptic regularity. Henceforth, up to a subsequence, $\{B_j\}$ converges a.e. to a smooth parellel section $B$ of $(\mathcal E,\nabla)$.
\end{proof}

\subsection{Parallel projection and splitting of the holomorphic tangent bundle}
Applying Theorem~\ref{thm:compactness} with $\mathcal{E}=\End(TX),B_j=A_{\varepsilon_j}$, we obtain the following proposition.

\begin{proposition}\label{prop:projection}
After passing to a subsequence, $A_{\varepsilon_j}$ converges almost everywhere and in every finite $L^p$ to a smooth orthogonal projection $P$ with respect to $h$, and
\begin{equation}\label{eq:projection}
 \rank P=m=n-\nu(K_X),\qquad \nabla^hP=0.
\end{equation}
\end{proposition}
\begin{proof}
Obviously $P$ is smooth and parallel. Using Lemma~\ref{lem:eigenvalues}, we have
\begin{equation*}
     \sigma_k(P)=\int_X\sigma_k(P)\rho\,dV
 =\lim_{j\to\infty}\int_X\sigma_k(A_{\varepsilon_j})\rho_{\varepsilon_j}\,dV
 =\binom mk.
\end{equation*}
Therefore the characteristic polynomial of $P$ is
\begin{equation*}
     \det(t\Id-P)=\sum_{k=0}^n(-1)^k\sigma_k(P)t^{n-k}
 =t^{n-m}(t-1)^m.
\end{equation*}
Hence $P$ is an orthogonal projection.
\end{proof}

\begin{proposition}\label{prop:splitting along a flat subbundle}
    Let $E=\operatorname{Im}P\subset TX$. Then $TX$ splits orthogonally into two parallel and involutive subbundles $E$ and $E^\perp=\ker P$, where $E$ is Hermitian flat. In particular, $\rtf(X)=\nu(K_X)$.
\end{proposition}

\begin{proof}
Lemma~\ref{lem:convergence of T_epsilon and S(A_epsilon)} implies that
\begin{equation*}
    \int_X \mathcal S(A_\varepsilon)\rho_\varepsilon \, dV \longrightarrow 0.
\end{equation*}
By the dominated convergence theorem, we have
\begin{equation*}
\int_X \mathcal S(P)\rho \, dV = 0.
\end{equation*}
Since $\mathcal S_x(P)\geq 0$ for all $x\in X$ and $\rho>0$ a.e., the continuity of $\mathcal S_x(P)$ with respect to $x$ forces $\mathcal S_x(P)=0$ for every $x\in X$. By Lemma~\ref{lem:scalar curvature}, this implies that the holomorphic sectional curvature vanishes identically on $E$. Thus $E$ is a flat subbundle.

Since $P$ is an orthogonal projection, the subbundles $E=\operatorname{Im} P$ and $E^\perp=\operatorname{Ker} P$ are orthogonal. Indeed, for any $u\in E$ and $v\in E^\perp$, there exists $\widetilde u\in TX$ such that $u=P(\widetilde u)$, and by the self-adjointness $P^*=P$, we have
\begin{equation*}
    h(u, v) = h(P(\widetilde u), v) =  h(\widetilde u, P(v)) = 0.
\end{equation*}
Thus, $TX=E\oplus E^\perp$ is an orthogonal splitting.

Furthermore, the parallelism $\nabla^h P=0$ guarantees that these subbundles are preserved under covariant differentiation, i.e., for every local smooth section $u\in E$ and $w\in TX$,
\begin{equation*}
    \nabla^h_w u=\nabla^h_w(Pu)=P(\nabla^h_w u)\in E.
\end{equation*}
The same result holds for any $v\in E^\perp$. Thus, $E$ and $E^\perp$ are parallel. Both bundles are holomorphic subbundles, since $\nabla^h P = 0$ also implies $\bar{\partial}P=0$.

Because the K\"ahler connection is torsion-free, the Lie bracket of two vector fields $u,u'\in E$ is given by
\begin{equation*}
    [u, u']=\nabla^h_u u'-\nabla^h_{u'}u= \nabla^h_u(Pu')-\nabla^h_{u'}(Pu)=P(\nabla^h_u u'- \nabla^h_{u'}u) \in E,
\end{equation*}
which proves that $E$ is involutive. The same argument holds for $E^\perp$.

Finally, we give the proof of $\nu(K_X)=\rtf(X)$ below (see \cite[Theorem~1.7]{HLWZ18}). The existence of the flat subbundle $E$, together with the argument in the Remark~\ref{rmk:flat bundle}(1), implies that
\begin{equation*}
\rtf(X) \leq n - \operatorname{rank}E = \nu(K_X).
\end{equation*}
Conversely, let $\rtf(X) = k$. Then by definition we have
\begin{equation*}
    \dim \ker(\Ric(\omega_h)_x) \geq \dim V_x \geq n - k,
\end{equation*}
where $\Ric(\omega_h)$ is considered as an endomorphism. Hence,
\begin{equation*}
    \operatorname{rank} \Ric(\omega_h)_x \leq k \quad \text{and} \quad \Ric(\omega_h)^{k+1}=0,
\end{equation*}
which implies $\alpha^{k+1}=0$, so $\nu(K_X) \leq k = \rtf(X)$. This completes the proof.
\end{proof}

\begin{remark}\label{rmk:flat bundle}
\leavevmode
\begin{enumerate}
    \item We further examine the local geometry of $X$. By Frobenius theorem, $X$ can locally split as a product of two submanifolds $(X_1,z)\times (X_2,w)$. Indeed, if $u$ and $v$ are commuting coordinate fields tangent to $E$ and $E^\perp$ respectively, the torsion-free condition gives $\nabla^h_u v=\nabla^h_{v}u$. Since $\nabla^h_u v \in E^\perp$ and $\nabla^h_{v}u\in E$, the orthogonal splitting forces $\nabla^h_u v=\nabla^h_{v}u=0$. Metric compatibility then shows that each diagonal metric block with respect to $E$ or $E^\perp$ is independent of the coordinates of the other one, and the off-diagonal blocks vanish by orthogonality. More precisely, suppose that $p_1,p_2$ are natural projections, then $h=p_1^*h_1+p_2^*h_2$, where $h_1$ and $h_2$ are locally induced metric on $X_1$ and $X_2$ respectively, $h_1$ is even flat. Immediately, there is $E_x\subset V_x,\forall x\in X$.
    \item By de Rham decomposition, the universal cover, with lifted metric, has a holomorphic isometric splitting
    \begin{equation}\label{eq:universal}
    (\widetilde X,\widetilde h)\cong (\mathbb{C}^m,h_0)\times(Y,h_Y),
    \end{equation}
    where $h_0$ is flat Euclidean metric and $Y$ is complete and simply connected with semi-negative holomorphic sectional curvature. The lifted bundle of $E$ is tangent to $\mathbb{C}^m$.
\end{enumerate}    
\end{remark}

\section{A Structure Theorem: Construction of a Flat Torus Bundle}\label{sec:structure thm}
Since $E\subset TX$ is a flat subbundle of rank $m=n-\nu(K_X)$ and $\rtf(X)=\nu(K_X)$ by Proposition~\ref{prop:splitting along a flat subbundle}, it is easy to see that $E_x\subset V_x$ for every $x\in X$ and $\min_{x\in X}\dim V_x=m$ by the definition of $\rtf(X)$. Thus
$$U=\{x\in X:\dim V_x=m\}$$ is a nonempty open set.

\subsection{Analytic closure of leaves and its properties}
\begin{proposition}\label{prop:analytic closures of leaves}
    Assume $m>0$. Let $W$ be the analytic closure of a leaf $L$ of $E$. Then $W$ is a smooth compact submanifold of $X$ with a finite \'etale cover by a complex torus. The induced metric on $W$ is flat; the inclusion $W\hookrightarrow X$ is totally geodesic; and $$T_xW\subset V_x\quad \text{for every point } x\in W.$$ In particular, every leaf meeting $U$ is compact.
\end{proposition}
\begin{proof}
    Since $E$ is Hermitian flat, by \cite[Theorem~1.1(4)]{DPPT24}, there is a finite \'etale cover $q:Z\to W$ such that $Z$ is an equivariant compactification of a connected abelian complex lie group $G$. Suppose that $O$ is the open orbit in $Z$, which is biholomorphic to $G$ and dense in $Z$. Put $\dim Z(=\dim W)=d$ and write $j:Z\to X$ for the composition of $q$ with the inclusion.
    
    In the first part of the proof, we aim to prove that $Z$ is a complex torus $T$. Choose a basis $\xi_1.\cdots,\xi_d$ in the Lie algebra of $G$, then 
    \begin{equation*}
        s_i(z)=\frac{d}{dt}\bigg|_{t=0}j(\exp(t\xi_i)\cdot z),
    \end{equation*}
    are pointwise linearly independent on $O$. Write $b=|s_1\wedge\cdots\wedge s_d|^2$ under the metric $\wedge^d h$, then it is continuous on $Z$. Furthermore, it is positive on $O$ and vanishes on $Z\backslash O$. The second assertion follows from the fact that the singular locus is invariant under the group action of $T$ and a $d$-dimensional orbit through a smooth point is open and hence meets $O$. Let $g=j^*h$, then $g$ is indeed a K\"ahler metric on $O$. By Gauss equation, $H_g\leq 0$ since $j$ is an immersion on $O$ and hence
    \begin{equation*}
        \Delta_g\log b=-s_g\geq 0
    \end{equation*}
    by Lemma~\ref{lem:scalar curvature}. Since the positive maximum of $b$ on $Z$ must be attained in $O$, the maximum principle shows that $b$ is a positive constant on $T$, which is in contradiction with the continuity of $b$ on $Z$. Hence $Z\backslash O$ is empty and $Z$ is indeed a complex torus $T$. In particular, $W$ is smooth. Now $s_g=0$, so $H_g=0$ by Lemma~\ref{lem:scalar curvature} and hence $g$ is a flat metric. By Gauss equation, the second fundamental form of $T$ in $X$ vanishes. Both conclusions descend to $W$ as $q:T\to W$ is a finite \'etale cover.

    On $T$ consider the closed real $(1,1)$-form $\beta=-\frac{1}{2\pi}j^*\Ric(\omega_h)$ and hence $[\beta]=j^*c_1(K_X)=c_1(j^*K_X)\in H^2(T,\mathbb Z)$. For any point $x\in W$ and every nonzero $u\in T_xW$, $H_h(u)=0$ since $W\hookrightarrow X$ is totally geodesic and the induced metric is flat. By \cite[Lemma~2.1(1)]{HLWZ18}
    \begin{equation}\label{eq:semi-negativity of the curvature}
        R^h(u,\bar u,v,\bar v)\leq 0\quad \text{ for all } v\in T_xX.
    \end{equation}
    Taking the trace of \eqref{eq:semi-negativity of the curvature} over $T_xX$ shows that $\beta$ is semi-positive on $T$. Write $T=\mathfrak t/\Lambda_W$, where $\mathfrak t$ is the Lie algebra of $T$ and $\Lambda_W$ is a lattice corresponding to $W$ since $q:T\to W$ is an \'etale cover. Then $E$ can be lifted to a foliation on $T$ given by the translates of a complex subspace $F\subset\mathfrak t$. As $E_x\subset V_x$, contraction of $\beta$ with the translate of any vector in the underlying real space $F_\mathbb{R}$ vanishes everywhere on $T$, i.e. $\beta$ annihilates $F_{\mathbb R}$.

     In the following argument, we aim to show that $T_xW\subset V_x$. For this purpose, we first prove $\beta=0$. Let $\tau_a$ denote translation by $a\in T$ and let $d\mu$ be the normalized Haar measure. Then we can obtain an average form
     \begin{equation*}
         \bar\beta=\int_T\tau_a^*\beta\,d\mu(a),
     \end{equation*}
     which is invariant under translation, annihilates $F_{\mathbb R}$ and represent the same cohomology class as $\beta$. Identifying a $(1,1)$-form with an endomorphism, we claim that its real kernel $D:=\ker\bar\beta\subset\mathfrak t_{\mathbb R}$ defines a complex subtorus $A:=D/(D\cap\Lambda_W)$ of $T$. For any $\lambda,\lambda'\in\Lambda_W$, we can define a map $f_{\lambda,\lambda'}(s,t)=[s\lambda+t\lambda']\in T$, where $(s,t)\in (\mathbb{R/Z})^2$. Then $f^*_{\lambda,\lambda’}\bar\beta=\bar\beta_0(\lambda,\lambda')ds\wedge dt$ by the translation invariation of $\bar\beta$, where $\bar\beta_0$ is $\bar\beta$ at the origin point. Therefore,
     \begin{equation*}                       \int_{(\mathbb{R/Z})^2}f^*_{\lambda,\lambda‘}\bar\beta=\bar\beta_0(\lambda,\lambda')\in\mathbb Z
     \end{equation*}
     since $[\bar\beta]\in H^2(T,\mathbb Z)$. Hence the matrix of $\bar\beta_0$ in a lattice basis has integer entries, so it can be seen that $D\cap \Lambda_W$ has full lattice. Since $JD=D$, it follows that $A=D/(D\cap\Lambda_W)$ is a complex subtorus of $T$.

     Choose $t\in T$ with $q(t)\in L$, then the lifted leaf through $t$ lies in $t+A$ since $F_\mathbb{R}\subset D$. Every path in $L$ starting at $q(t)$ lifts through $q$ to a path in this lifted leaf. Hence $L\subset q(t+A)$. However, $q(t+A)$ is an analytic subset of $W$, which implies that $W=q(t+A)$. Henceforth, $A=T$ and $\bar\beta=0$ as $q$ is a finite \'etale cover. It follows that $\beta=0$ and hence for every $u\in T_xW$, $u\in V_x$ by \eqref{eq:semi-negativity of the curvature} and \cite[Lemma~2.1(2)]{HLWZ18}.
     
     Finally, for any point $x\in L\cap U$, there is $m=\dim L\leq\dim W\leq\dim V_x=m$. Hence $TW=E|_W$ and $L=W$ is compact. This proves our last assertion.
\end{proof} 

\subsection{Structure theorem: A flat torus bundle}
Following the proof of \cite[Theorem E]{WZ02}, in which they attributed the credit to \cite{Eberlein82}, we obtain the following structure theorem. Furthermore, we refine their proof since we choose a compact leaf $L$ below, rather than a complete one, by Proposition~\ref{prop:analytic closures of leaves}.
\begin{proposition}\label{prop:torus-bundle}
If $0<m<n$, there exist a finite unramified cover $X'\to X$, a complex torus $T$ of dimension $m$, and a compact K\"ahler manifold $B$ of dimension $\nu$ such that
\begin{equation*}
    f:X'\longrightarrow B
\end{equation*}
is a holomorphic and metric fiber bundle over $B$ with fiber $T$. Moreover, $H_{h_B}\leq0$, and
\begin{equation}\label{eq:isom of canonical bundle}
     K_{X'}\cong f^*K_B.
\end{equation}
\end{proposition}
\begin{proof}
    By \eqref{eq:universal}, we can write $\pi:\widetilde X\cong\mathbb C^m\times Y\to X$ for the universal covering and $\Gamma$ for its deck group. Hence each $\gamma\in\Gamma$ is of the form
    \begin{equation*}
        \gamma(z,y)=(U_\gamma z+a_\gamma,\phi_\gamma(y)),
    \end{equation*}
    where $U_\gamma\in U(m),a_\gamma\in\mathbb C^m$ and $\phi_\gamma$ is a holomorphic isometry of $Y$. Let $p:\mathbb C^m\times Y\to Y$ be the natural projection, then $O=p(\pi^{-1}(U))$ is nonempty and open. For each $\phi_\gamma\neq \Id_Y$, the fixed point set $F_\gamma=\{y\in Y:\phi_\gamma(y)=y\}$ is a proper closed analytic subset of $Y$. Since $\Gamma$ is a countable set, the Baire category theorem implies that there exists a point $y_0$ in $O\backslash\cup F_\gamma$. Then the leaf $L=\pi(\mathbb C^m\times\{y_0\})$ meets $U$ and is compact by Proposition~\ref{prop:analytic closures of leaves}. By the choice of $y_0$, the stabilizer of the slice $\mathbb C^m\times\{y_0\}$ is precisely $K=\{\gamma\in\Gamma:\phi_\gamma=\Id_Y\}$. Hence $L=\mathbb C^m/K$ is compact. By Bieberbach's theorem (see \cite[Theorem~1]{Yau72}), all translations in $K$ form a lattice $\Lambda\cong\mathbb Z^{2m}\subset\mathbb C^m$.

    As $\Lambda$ is normal in $\Gamma$, then for any $\gamma\in\Gamma$, the unitary transformation $U_\gamma$ must preserve the lattice. So all these $U_\gamma$ form a finite group, and $\Gamma_1:=\{\gamma\in\Gamma:U_\gamma=\Id \}$ has finite index in $\Gamma$. Therefore, $(\mathbb C^m\times Y)/\Gamma_1\longrightarrow X$
    is a finite unramified cover, and hence $(\mathbb C^m\times Y)/\Gamma_1$ is compact. Put $\Delta:=\Gamma_1/\Lambda$. We conclude that $Y/\Delta$ is compact as well, since it is the image of the projection of $(\mathbb C^m\times Y)/\Gamma_1$ onto the second factor.

    Next, we claim that $\Delta$ is discrete. Suppose to the contrary that there exists a sequence of distinct elements $\delta_j\in\Delta$ converging to the identity. Choose lifts $\gamma_j\in\Gamma_1$, we can assume that $a_{\gamma_j}$ belongs to a fixed compact fundamental parallelepiped. Then $\gamma_j(0,y_0)=(a_{\gamma_j},\delta_j(y_0))$ remains in a compact subset of $\mathbb C^m\times Y$, which is a contradiction since the deck transformation acts properly discontinuously. Thus $\Delta$ is discrete.

    Put $T=\mathbb C^m/\Lambda$, then $\Delta$ can also acts on $T\times Y$ by $\delta\cdot(t,y)=(t+\rho(\delta),\delta\cdot y)$. This action is properly discontinuous. Observing that 
    \begin{equation*}
        \{\delta\in\Delta:\delta(C)\cap C\neq\varnothing\}=\{\delta\in\Delta:\delta(T\times C)\cap (T\times C)\neq\varnothing\},
    \end{equation*}
    for any compact subset $C$ of $Y$. Hence $\Delta$ acts on $Y$ properly discontinuously as well.
    
    Notice that there exists a homomorphism
    \begin{equation*}
        \rho:\Delta\longrightarrow T,\qquad \rho([\gamma])=a_\gamma\bmod\Lambda.
    \end{equation*}
    Since the group $\Gamma$ is finitely generated, $\rho(\Delta)$ is also finitely generated. Write $\Delta'$ for the kernel of the map $\rho$ from $\Delta$ to the torsion part of $\rho(\Delta)$. Then it is easy to see that $\Delta'$ acts freely on $Y$. 

    Let $\Gamma'\subset \Gamma_1$ be the inverse image of $\Delta'$. Then we have a finite unramified cover $X':=\widetilde X/\Gamma'\to X$, and a holomorphic surjection $f:X'\to B:=Y/\Delta'$ induced by the projection of $\widetilde X$ to $Y$. Here $B$ is a compact K\"ahler manifold, and the metric on $Y$ descends to a K\"ahler metric $h_B$ on $B$ with $H_{h_B}\leq 0$. Indeed, $f$ makes $X'$ a holomorphic and metric fiber bundle over $B$ with fiber being a complex torus $T$.
    
    Descending constant vector fields on $\mathbb C^m$ under $\Gamma'$ gives a global holomorphic frame of $T_{X'/B}$. Taking determinants in the tangent exact sequence yields $K_{X'}\cong f^*K_B$ since $K_{X'/B}\cong \mathcal{O}_{X'}$.
\end{proof}

\section{Semi-ampleness of the Canonical Bundle}\label{sec:semi-ampleness}
Indeed, using the finite unramified cover given in Theorem~\ref{thm:torus-bundle}, one can show the semi-ampleness of the canonical bundle for a compact K\"ahler manifold with semi-negative holomorphic sectional curvature. 
Before proving Theorem~\ref{thm:torus-bundle}, some preparations are needed. Firstly, it is well-known that under the semi-negative curvature condition $H_h\leq 0$, if $\int_X c_1(K_X)^n>0$, then $X$ is projective and $K_X$ is ample (see \cite[Section~2, pp.~305--306]{DT19}).

Now we can prove Theorem~\ref{thm:torus-bundle}.
\begin{proof}[Proof of Theorem~\ref{thm:torus-bundle}]
  Firstly, we prove that the base $B$ is projective and $K_B$ is ample in proposition~\ref{prop:torus-bundle}.
  Put $\omega'=q^*\omega_h$ and $\alpha_B=2\pi c_1(K_B)$, where $q:X'\to X$ is the given covering map. Since $q$ is unramified and $K_{X'}\cong f^*K_B$ by Proposition~\ref{prop:torus-bundle}, we have $q^*\alpha=2\pi c_1(K_{X'})=f^*\alpha_B$. By the definition of numerical dimension $\nu(K_X)=\nu$, there is 
    \begin{equation*}
        \begin{aligned}
            0<\deg(q) \int_X \alpha^\nu\wedge \omega_h^m=&\int_{X'} f^*\alpha_B^\nu\wedge(\omega')^m\\
            =&  \int_T(\omega'|_T)^m\int_B \alpha_B^\nu
        \end{aligned}
    \end{equation*}
    Hence $\int_B \alpha_B^\nu>0$, which implies that $B$ is projective and $K_B$ is ample.
  Now by Proposition~\ref{prop:torus-bundle}, we only need to consider the cases $\nu=0$ and $\nu=n$.
  If $\nu=0$, Proposition~\ref{prop:splitting along a flat subbundle} gives a flat metric on $TX$. Then the splitting \eqref{eq:universal} implies that $\widetilde X\cong \mathbb C^n$. Take $X'=T$ and let $B$ be a point. Similarly, if $\nu=n$, then $\int_X c_1(K_X)^n>0$ implies that $X$ is projective and $K_X$ is ample. Take $X'=B=X$ and let $T$ be a point.
  
 The assertion about holomorphic bisectional curvature follows from the fact that its semi-negativity is a stronger condition than that of the holomorphic sectional curvature.
\end{proof}
\begin{remark}
The finite cover $X'$ constructed above is diffeomorphic to $T\times B$ as a smooth fiber bundle over $B$, by the argument in \cite[p.~280]{WZ02}. In general, a global biholomorphic or isometric product decomposition can fail even after passing to a further finite cover (see \cite[pp.~265, 282]{WZ02}).
\end{remark}

\begin{lemma}\label{lem:semiample-kappa-nu}
Let $X$ be a compact K\"ahler manifold, and let $L$ be a semi-ample
line bundle on $X$. Then the Iitaka dimension and the numerical dimension of $L$ coincide:
\begin{equation*}
\kappa(L)=\nu(L).
\end{equation*}
\end{lemma}
\begin{proof}
Choose $l>0$ such that $L^{\otimes l}$ is globally generated, and let $f\colon X\to \mathbb{P}^N$ be the associated morphism. Write its Stein factorization as
\begin{equation}\label{eq:stein}
X\xrightarrow{\varphi} S\xrightarrow{g}\mathbb{P}^N,
\end{equation}
where $\varphi_*\mathcal{O}_X=\mathcal{O}_S$ , $g$ is finite and $S$ is normal and projective. Let $H=g^*\mathcal{O}_{\mathbb{P}^N} (1)$, then $H$ is ample, and $L^{\otimes l}\cong \varphi^*H$. Since by projection formula $H\otimes_{\mathcal O_S} \varphi_*\mathcal O_X\cong \varphi_*(\varphi^* H\otimes_{\mathcal O_X} \mathcal O_X)$,  there is
\begin{equation*}
H^0(X,L^{\otimes lk}) \cong H^0(S,H^{\otimes k})
\end{equation*}
for any $k\in\mathbb Z_+$. The asymptotic growth of the right-hand side is $k^{\dim S}$, so $\kappa(L)=\dim S.$

Let $\omega_{\mathrm{FS}}$ be the Fubini--Study metric on $\mathbb{P}^N$, and let $\eta=f^*\omega_{\mathrm{FS}}$. The generic rank of $\eta$ is $\dim S$. Hence, $\eta^{\dim S+1}=0$ and $\eta^{\dim S}\neq 0$. Since
$c_1(L^{\otimes l})=[\eta]$, these equalities imply $\nu(L)=\dim S$. Therefore, $\kappa(L)=\dim S=\nu(L)$.
\end{proof}

\begin{proof}[Proof of Theorem~\ref{thm:main}]
By Theorem~\ref{thm:torus-bundle}, there exist a finite unramified cover
$q:X'\to X$ and a holomorphic and metric fiber bundle $f:X'\to B$
such that
\begin{equation*}
    q^*K_X\cong K_{X'}\cong f^*K_B.
\end{equation*}
If $\nu(K_X)>0$, then $K_B$ is ample and $q^*K_X\cong K_{X'}$ is semi-ample. If $\nu(K_X)=0$, then $q^*K_X\cong K_{X'}$ is trivial and hence semi-ample. Therefore, $K_X$ is semi-ample by using \cite[Theorem~1.20]{Fujita83}. 
Consequently, Lemma~\ref{lem:semiample-kappa-nu}(2) and Proposition~\ref{prop:splitting along a flat subbundle} give
\begin{equation*}
    \kappa(K_X)=\nu(K_X)=r_{\mathrm{tf}}^-(X).
\end{equation*}
\end{proof}
\begin{remark}
    Now it is easy to see that $\nu(K_X)=n$ can be obtained by the quasi-negativity of the holomorphic sectional curvature, and $\nu(K_X)=0$ implies that $X$ is a flat complex torus up to a finite unramified cover, see also \cite[Proposition~2.2]{HLW16}. Hence, we give another way to prove that the quasi-negativity of the holomorphic sectional curvature implies the ampleness of the canonical bundle.
\end{remark}

\begin{proof}[Proof of Corollary~\ref{cor:projective-cover}]
    It remains to prove the last equality. The Stein factorization in \eqref{eq:stein} gives a connected-fiber morphism $\varphi:X\to S$. If there exists a curve $C\subset X$ satisfying that $\varphi(C)$ is not a point but $K_X \cdot C=0$, then $\varphi^*H\cdot C=H\cdot\varphi_* C=0$, which is a contradiction since $H$ is ample.
    Also, it is easy to see that $K_X$ is numerically trivial on the fibers, since $K_X^{\otimes l}\cong\varphi^* H$ if one take $L=K_X$ in Lemma~\ref{lem:semiample-kappa-nu}.
    Hence, $\varphi$ is a nef reduction and $n(K_X)=\dim S$. 
\end{proof}

\end{document}